\documentclass{amsart}

\newtheorem{tm}{Theorem}[section]
\newtheorem{ap}{Assumption}[section]

\newtheorem{lm}{Lemma}[section]

\theoremstyle{remark}
\newtheorem{rk}{Remark}[section]

\numberwithin{equation}{section}

\usepackage{graphicx}
\usepackage{extarrows}
\usepackage{latexsym}
\usepackage{amsmath}
\usepackage{amssymb}
\usepackage{amsfonts}
\usepackage{verbatim}
\usepackage{mathrsfs}
\usepackage[modulo]{lineno}
\usepackage[latin1]{inputenc}
\usepackage{color}
\usepackage{xcolor}
\usepackage[colorlinks,citecolor=blue,urlcolor=blue]{hyperref}
\usepackage{soul}

\newcommand{\ee}{\mathbb E}

\newcommand{\pp}{\mathbb P}
\newcommand{\nn}{\mathbb N}
\newcommand{\rr}{\mathbb R}

\newcommand{\LL}{\mathcal L}

\newcommand{\PP}{\mathcal P}

\newcommand{\OOO}{\mathscr O}

\newcommand{\<}{\langle}
\renewcommand{\>}{\rangle}
\allowdisplaybreaks
\allowdisplaybreaks[4]
\newcommand{\e}{\mathrm{e}}
\newcommand{\dd}{\mathrm{d}}

\newcommand{\abs}[1]{\lvert #1\rvert}
\newcommand{\norm}[1]{\lVert #1\rVert}

\begin{document}

\title[Moment Divergence of Euler Scheme for Superlinear SPDEs]
{Moment Divergence of Fully Discrete Euler Approximations for Superlinear SPDEs}
\author{Zhihui LIU}
\thanks{Department of Mathematics \& National Center for Applied Mathematics
Shenzhen (NCAMS) \& Shenzhen International Center for Mathematics, Southern
University of Science and Technology, Shenzhen 518055, P.R. China,
liuzh3@sustech.edu.cn.}
\author{Xiaoming WU}
\thanks{Department of Mathematics, Southern University of Science and
Technology, Shenzhen 518055, P.R. China, 12331004@mail.sustech.edu.cn.}
\date{}
\subjclass[2020]{}

\begin{abstract}
We study moment divergence of spectral Galerkin--Euler approximations for a class of superlinear stochastic partial differential equations (SPDEs) driven by an additive infinite-dimensional Wiener process whose covariance operator need not share an eigenbasis with the Laplacian. We show that, for every fixed Galerkin space containing a given Laplacian eigenmode excited by the noise, all positive moments of the approximations diverge both under time-step refinement on a fixed finite interval and in the long-time limit with a fixed step size, no matter how smooth the covariance operator is.
\end{abstract}

\maketitle

\section{Introduction}

SPDEs provide a natural framework for modeling spatially distributed systems subject to random perturbations \cite{DZ14}. An important class comprises stochastic reaction-diffusion equations, including the stochastic Allen--Cahn equation, the stochastic Nagumo equation, and the stochastic cubic-quintic Ginzburg--Landau equation. In this paper, we consider the following stochastic reaction-diffusion equation:
\begin{align}\label{spde}
\dd X(t,\xi)
&=[\Delta X(t,\xi)+f(X(t,\xi))]\dd t + \dd W(t,\xi),
\quad (t,\xi)\in\rr_+\times\OOO,
\end{align}
with the homogeneous Dirichlet boundary condition and initial value $X(0, \cdot)=X_0(\cdot)$. Here, $\OOO \subset \rr^d$ is a bounded domain. The precise setting and assumptions on Eq.~\eqref{spde} are given in Section~\ref{sec-pre}.

The nonlinear drift function $f$ in Eq.~\eqref{spde} is allowed to grow superlinearly and therefore need not satisfy the classical global Lipschitz condition. Although an appropriate sign condition on its leading term gives the drift a dissipative structure, the standard numerical analysis based on global Lipschitz continuity is no longer applicable.

A variety of numerical methods have been proposed to overcome this difficulty for superlinear SPDEs. Drift-implicit methods exploit the dissipativity or monotonicity structure of the drift and provide stable fully discrete approximations \cite{CHS21, Liu22, Liu26, LL25, LQ20}. Tamed and truncated methods retain an explicit treatment while modifying the superlinear function when the numerical solution becomes large \cite{BJ19, Brehier22, JLP20, LS26, Wang20}. We also refer to \cite{BCU24, BCH19} for splitting methods instead of separating the nonlinear flow from the linear and stochastic components of stochastic Allen--Cahn and other semilinear stochastic heat equations. These approaches show that stability and convergence can be recovered by implicitly treating the superlinear drift, modifying its explicit contribution, or resolving it via a suitable splitting.

Without such a stabilization, standard Euler approximations may exhibit fundamentally different behavior. The authors in \cite{HJK11} proved strong and numerically weak divergence of the Euler--Maruyama method for superlinear stochastic ordinary differential equations. This finite-dimensional result naturally raised the question of whether the same divergence phenomenon persists for infinite-dimensional superlinear SPDEs.

This question was partially answered by \cite{BHJKLS19}, where the authors proved strong and numerically weak divergence for spectral Galerkin exponential Euler and linear-implicit Euler approximations for Eq. \eqref{spde} with polynomial nonlinearities driven by a cylindrical Wiener process. Motivated by this not-so-surprising result, as the cylindrical Wiener process is quite irregular, we further ask {\it whether the same rare-event divergence mechanism persists for a more general class of superlinear SPDEs driven by general $Q$-Wiener processes}. {\it Can increasing the regularity of the covariance operator $Q$ prevent the blow-up phenomenon of Euler-type approximations}? In this paper, we solve this question affirmatively for every fixed Galerkin space containing at least one Laplacian eigenmode excited by the noise, no matter how smooth the covariance operator is.

We consider spectral Galerkin approximations in space combined with time stepping of either linear-implicit Euler type, in which the Laplacian is treated implicitly and the superlinear drift explicitly, or exponential Euler type. Under a dissipative superlinear condition on the drift and suitable assumptions on the driven $Q$-Wiener process, we establish divergence of every positive moment in two temporal regimes for any fixed Galerkin space. First, for a fixed terminal time, the moments of the approximations at the terminal time diverge as the temporal mesh is refined. Second, with a fixed step size, the moments diverge as the number of iterations approaches infinity. In particular, the noise covariance operator $Q$ need not be diagonal with respect to the eigenbasis of the Laplacian. These results indicate, in particular, that increasing the regularity of the covariance operator $Q$ cannot prevent the blow-up phenomenon in these Euler-type approximations.

The rest of the paper is organized as follows. Section~\ref{sec-pre} introduces the main assumptions and main results. The finite-time and long-time moment divergence results are proved in Sections~\ref{sec-finite} and~\ref{sec-long}, respectively. Section~\ref{sec-exp} extends the analysis to the spectral Galerkin exponential Euler approximations. Finally, in Section~\ref{sec-num}, we design numerical experiments to verify the theoretical results.

\section{Preliminaries and main results}
\label{sec-pre}

\subsection{Notations}

For $p \ge 1$, we denote by $(L_\xi^p,\|\cdot\|_{L_\xi^p})$ the usual real-valued Lebesgue space $L^p(\OOO)$. Let $H=\{u\in L_\xi^2: u|_{\partial\OOO}=0\}$, with inner product and norm denoted by $\langle\cdot,\cdot\rangle$ and $\|\cdot\|$, respectively. We denote by $A:\operatorname{Dom}(A)\subset H\to H$ the Dirichlet Laplacian operator. Then $-A$ possesses positive eigenvalues $\{\lambda_k\}_{k\in\nn_+}$ in increasing order, with corresponding eigenvectors $\{e_k\}_{k\in\nn_+}$ vanishing on $\partial\OOO$. Moreover, $A$ is the infinitesimal generator of an analytic $C_0$-semigroup $S(t)=e^{tA}$, and one can define the fractional power $(-A)^{\theta/2}$, $\theta\in\rr$, with domain $\dot H^\theta$ equipped with the norm  
$
\norm{u}_\theta
= \norm{(-A)^{\theta/2}u}
$, $u \in \dot H^\theta$.
In particular, one has 
$ \dot H^1=H_0^1:=\{u, \nabla u\in L_\xi^2: u|_{\partial \OOO}=0\} $,
  and its dual is 
$\dot H^{-1}$ with pairing ${}_{-1}\<\cdot,\cdot\>_1$. 

Let $U=L_\xi^2$ and let $Q$ be a self-adjoint positive-semidefinite operator on $U$. Set $U_0:=Q^{1/2}U$, and denote by $(\mathcal L_2^0,\|\cdot\|_{\mathcal L_2^0})$ the space of Hilbert--Schmidt operators from $U_0$ to $H$, where $\mathcal L_2^0:=\mathrm{HS}(U_0;H)$. Let $W:=\{W(t):t\ge0\}$ be a $U$-valued $Q$-Wiener process on the stochastic basis $(\Omega,\mathcal F,\{\mathcal F_t\}_{t\ge0},\mathbb P)$, i.e., there exist an orthonormal basis $\{g_m\}_{m=1}^\infty$ of $U$ consisting of eigenvectors of $Q$ with corresponding eigenvalues $\{\widetilde q_m\}_{m=1}^\infty$, and a sequence of mutually independent one-dimensional Brownian motions $\{\beta_m\}_{m=1}^\infty$ such that $W(t)=\sum_{m=1}^\infty\sqrt{\widetilde q_m}\,g_m\beta_m(t)$ for $t\ge0$.


\subsection{Main assumptions}

We next state the assumptions on the function $f$ and the noise covariance operator $Q$ in Eq.~\eqref{spde}. Throughout the paper, for simplicity, we assume that the initial value $X_0$ is a deterministic element of $H$.

\begin{ap} \label{ap-drift}
The function $f:\rr\to\rr$ is continuous and there exist positive constants $q>1$, $L_1$, $L_2$,
and $L_3$ such that 
\begin{align}
|f(\xi)| \le L_1(1+|\xi|^q), \quad 
\xi f(\xi) \le L_2 - L_3 |\xi|^{q+1}, \quad \xi\in\rr.
\end{align}
\end{ap}

Throughout the paper, we  assume that $q>1$ when $d=1,2$, and that
$1<q\le(d+2)/(d-2)$ when $d \ge 3$. 
Under this restriction, we have the Sobolev embeddings
\begin{align}
\dot H^1
\hookrightarrow
L_\xi^{q+1}
\hookrightarrow
H
\hookrightarrow
L_\xi^{(q+1)/q}
\hookrightarrow
\dot H^{-1},
\end{align} 
so we can define the Nemytskii operator $F: L_\xi^{q+1}\to L_\xi^{(q+1)/q}$ associated with $f$ by
\begin{align*}
F(u)(\xi)&:=f(u(\xi)),
\quad u\in L_\xi^{q+1},\quad \xi\in\OOO.
\end{align*}

\begin{ap} \label{ap-noise}
There exist constants $\beta \ge 0$ and $m \in \nn_+$ such that
\begin{align} \label{noise}
\norm{(-A)^{(\beta-1)/2}}_{\LL_2^0}<\infty, \quad 
q_m:= \norm{Q^{1/2} e_m}^2 > 0. 
\end{align}
\end{ap}

\begin{rk}
The first condition in \eqref{noise} covers both irregular and smooth noise, without requiring $Q$ to be diagonal in the eigenbasis of $A$. When $\beta=0$, it is the natural condition ensuring $H$-valued square integrability of the corresponding stochastic convolution of Eq.~\eqref{spde}. When $\beta=1$, it requires $Q$ to be a trace-class operator from $U$ to $H$, where we focus on trace-class noise. The second condition in \eqref{noise} requires the noise to excite at least one fixed Laplacian eigenmode; the noise may have zero variance in all remaining modes.
\end{rk}

Under the preceding preliminaries, Eq. \eqref{spde} can be written in
the abstract form
\begin{align}\label{see}
\begin{split} 
\dd X(t)
&=[AX(t)+F(X(t))]\dd t + \dd W(t), \quad t\in\rr_+;  \\
X(0)&= X_0.
\end{split}
\end{align}
We point out that the moment divergence analysis uses neither the well-posedness nor any regularity property of its
exact solution.

\subsection{Fully discrete Euler approximations}

We first use the spectral Galerkin approximations in space and then
apply a linear-implicit Euler discretization in time. The resulting
finite-dimensional recursion is the object of the subsequent analysis.

For every $N\in\nn_+$, define
$V_N=\operatorname{span}\{e_1,\ldots,e_N\}.$
Let $A_N: V_N \to V_N$ and $\PP_N: \dot H^{-1} \to V_N$ be the spectral Galerkin approximate Laplacian and the generalized orthogonal projection, respectively, i.e., 
$\<A_Nu_N,v_N\> =-\<\nabla u_N,\nabla v_N\>$ for all $u_N,v_N\in V_N$, and 
$\PP_N v=\sum_{k=1}^N {}_{-1}\<v,e_k\>_1e_k$ for all $v\in\dot H^{-1}$. 
Then the spectral Galerkin approximation of Eq. \eqref{see} is the
following $N$-dimensional stochastic differential equation in $V_N$:
\begin{align}\label{gal}
\begin{split}
\dd X^N(t)
&=[A_NX^N(t)+\PP_NF(X^N(t))]\dd t
+\PP_N \dd W(t),\quad t>0, \\
X^N(0)&=\PP_NX_0.
\end{split}
\end{align}

For a step size $\tau\in(0,1)$, the
linear-implicit Euler approximation of Eq. \eqref{gal} is to find the $V_N$-valued adapted process $\{X_j^N\}_{j \in \nn}$ defined by $X_0^N=\PP_NX_0$ and
\begin{align}\label{scheme}
X_{j+1}^{N}-\tau A_NX_{j+1}^{N}
&=X_j^{N}+\tau\PP_NF(X_j^{N})
+\PP_N\delta_jW, 
\end{align}
where $t_j=j\tau$ and $\delta_jW=W(t_{j+1})-W(t_j)$, $j \in \nn$. 
At each time step, \eqref{scheme} is a linear equation for
$X_{j+1}^N$ and can be uniquely solved almost surely. For later
use, we denote the corresponding resolvent by
$S_{N,\tau}=(\mathrm{Id}_N-\tau A_N)^{-1}$, 
where $\mathrm{Id}_N$ denotes the identity operator on $V_N$. Then
\eqref{scheme} is equivalent to
\begin{align}\label{res}
X_{j+1}^{N}
&=S_{N,\tau}X_j^{N}
+\tau S_{N,\tau}\PP_NF(X_j^{N})
+S_{N,\tau}\PP_N\delta_jW,
\quad j \in \nn.
\end{align}

\subsection{Main results}

We now state two moment divergence results for a fixed spectral Galerkin space. The first concerns time-step refinement on a fixed finite interval, whereas the second describes the long-time behavior for a fixed step size.

For notational convenience, we introduce
\begin{align}\label{const}
\begin{split}
c_{\OOO}=L_3|\OOO|^{-(q-1)/2},
\quad
& s_{N,\tau}=(1+\tau\lambda_N)^{-1},\quad
a_{N,\tau}=\frac12 c_{\OOO}\tau s_{N,\tau}, \\
\gamma_q:=\frac12 +\frac1{q-1}, \quad 
& \widehat\beta=\min\{\beta,1\},\quad
C_{\widehat\beta}
=\sup_{x>0} x^{1-\widehat\beta} (1+x)^{-2}.
\end{split}
\end{align}
It is clear that $C_{\widehat\beta}<\infty$ and 
\begin{align*}
\tau^{\widehat\beta/2}
&=
\begin{cases}
1,&\beta=0,\\
\tau^{\beta/2},&0<\beta<1,\\
\sqrt{\tau},&\beta\ge1.
\end{cases}
\end{align*}
For every $K>0$ satisfying
\begin{align}\label{k-cond}
K^2
&>C_{\widehat\beta}\lambda_1^{\widehat\beta-\beta}
\norm{(-A)^{(\beta-1)/2}}_{\LL_2^0}^2,
\end{align}
we introduce the uniform lower-bound constant
\begin{align}\label{pk}
p_K
&=1 - C_{\widehat\beta}\lambda_1^{\widehat\beta-\beta} K^{-2}
\norm{(-A)^{(\beta-1)/2}}_{\LL_2^0}^2
\in(0,1).
\end{align} 
Notice that $p_K$ is a uniform lower bound obtained from Markov inequality;
it is not asserted to be the exact moderate-increment probability in Section \ref{sec-finite}.

\begin{tm}[Finite-time divergence]\label{thm-main}
Let Assumptions~\ref{ap-drift} and \ref{ap-noise} hold. Fix $N\ge m$ and $T>0$.
For every $M \in \nn_+$ with $M>T$, let
$\tau=T/M$ and let $\{X_j^N\}_{j=0}^M$ be defined by \eqref{scheme}.
Then, for every $p>0$, there exist positive constants $C_1,C_2$, and $K>0$ satisfying \eqref{k-cond} such that
\begin{align}\label{moment-bound}
\ee \norm{X_M^N}^p
&\ge
C_1M^{\gamma_q+p/(q-1)} \exp(-C_2M^{2\gamma_q}) p_K^{M-1}2^{pq^{M-1}},
\end{align}
where $\gamma_q$ and $p_K$ are defined in \eqref{const} and 
\eqref{pk}, respectively. In particular,
\begin{align}\label{finite-div}
\lim_{M\to\infty} \ee \norm{X_M^N}^p =\infty.
\end{align}
\end{tm}

\begin{rk}
Suppose that the exact solution satisfies
$\sup_{t\in[0,T]}\ee \norm{X(t)}^p <\infty$.
Then the finite-time moment divergence result in Theorem~\ref{thm-main} implies the
strong divergence
$\lim_{M\to\infty} \ee \norm{X_M^N-X(T)}^p = \infty$.
It also implies divergence of the expectations for the unbounded observable
$\varphi(\cdot)=\norm \cdot^p$:
$\lim_{M\to\infty} \abs{\ee \varphi(X_M^N) - \ee \varphi(X(T))}=\infty.$
\end{rk}

\begin{tm}[Long-time divergence]\label{thm-long}
Let Assumptions~\ref{ap-drift} and \ref{ap-noise} hold. Fix $N\ge m$ and
$\tau\in(0,1)$.
Let $\{X_j^N\}_{j \in \nn}$ be defined by \eqref{scheme}. Then, for every
$p>0$,
\begin{align}\label{long-div}
\lim_{j\to\infty}\ee \norm{X_j^N}^p =\infty.
\end{align}
\end{tm}

\begin{rk}
Theorem~\ref{thm-long} shows that the numerical approximation does not admit
a $p$th-moment bound that is uniform in time. Hence, the scheme is unsuitable
for long-time approximation applications that require such a uniform moment estimate.
\end{rk}

\section{Finite-time divergence}
\label{sec-finite}

We first establish the deterministic and probabilistic estimates used in the two divergence results in Section~\ref{sec-pre}. Then we combine them to prove the finite-time divergence result in Theorem~\ref{thm-main}.

\subsection{Nonlinear and resolvent estimates}

We first derive the deterministic one-step estimate that drives the subsequent pathwise growth argument. The proof combines the dissipativity of $f$ with the spectral representation of the resolvent.

Since $A_Ne_k=-\lambda_ke_k$ for $k=1,\ldots,N$, the operator
$S_{N,\tau}$ is self-adjoint and positive definite, with
$S_{N,\tau}e_k=s_{k, \tau} e_k$,
$k=1,\ldots,N.$
Its smallest eigenvalue on $V_N$ is $s_{N,\tau}$.
Consequently, for every $z\in V_N$, we have
\begin{align}\label{res-bound}
s_{N,\tau}\norm z
&\le\norm{S_{N,\tau}z}
\le\norm z.
\end{align}

For $K>0$, define
\begin{align}\label{threshold}
R_{N,\tau,K}
&=\max\Big\{
\Big(\tfrac{2L_2|\OOO|}{c_{\OOO}}\Big)^{\frac{1}{q+1}},
\Big(\tfrac{4}{a_{N,\tau}}\Big)^{\frac{1}{q-1}},
\Big(\tfrac{4K\tau^{\widehat\beta/2}}{a_{N,\tau}}\Big)^{\frac{1}{q}},
2\Big(\tfrac{2}{a_{N,\tau}}\Big)^{\frac{1}{q-1}}
\Big\}.
\end{align}
The first three terms control, respectively, the constant in the dissipativity estimate, the linear contribution, and the moderate noise increment, while the last term ensures invariance of the growth region and the initial normalization used below.

\begin{lm} \label{lm-step}
Let $K>0$. If $v,h\in V_N$ satisfy $\norm v\ge R_{N,\tau,K}$ and
$\norm h\le K$, then
\begin{align}\label{grow}
\norm{
S_{N,\tau}v+\tau S_{N,\tau}\PP_NF(v)+\tau^{\widehat\beta/2}h
}
&\ge \frac{a_{N,\tau}}2\norm v^q.
\end{align}
\end{lm}

\begin{proof}
For $v\in V_N$, the definition of $\PP_N$, Assumption~\ref{ap-drift}, and
H\"older inequality imply that
\begin{align*}
-\<v,\PP_NF(v)\>
&=-\int_{\OOO}v(x)f(v(x))\,\dd x
\ge L_3\norm v_{L_\xi^{q+1}}^{q+1}-L_2|\OOO|
\ge c_{\OOO}\norm v^{q+1}-L_2|\OOO|.
\end{align*}
The first term in \eqref{threshold}, together with
$\norm v\ge R_{N,\tau,K}$, reduces the preceding estimate to
\begin{align*}
-\<v,\PP_NF(v)\>
&\ge\frac{c_{\OOO}}{2}\norm v^{q+1}>0.
\end{align*}
The Cauchy--Schwarz inequality then yields
\begin{align}
\label{f-v}
\norm{\PP_NF(v)}&\ge\frac{c_{\OOO}}{2}\norm v^q.
\end{align}
We next apply the reverse triangle inequality to the complete one-step
expression. Using \eqref{res-bound}, \eqref{f-v}, and the definition of
$a_{N,\tau}$ in \eqref{const}, we have
\begin{align}\label{grow-base}
\norm{
S_{N,\tau}v+\tau S_{N,\tau}\PP_NF(v)+\tau^{\widehat\beta/2}h
}
&\ge
\tau\norm{S_{N,\tau}\PP_NF(v)}
-\norm{S_{N,\tau}v}
-\tau^{\widehat\beta/2}\norm h\notag\\
&\ge
a_{N,\tau}\norm v^q
-\norm v-K\tau^{\widehat\beta/2}.
\end{align}
The second and third terms in \eqref{threshold} further provide
\begin{align*}
\norm v \le\frac{a_{N,\tau}}{4}\norm v^q, \quad 
K\tau^{\widehat\beta/2} \le\frac{a_{N,\tau}}{4}\norm v^q.
\end{align*}
Combining these bounds with \eqref{grow-base} proves \eqref{grow}.
\end{proof}

\subsection{Moderate noise increments}

To apply Lemma~\ref{lm-step}, we normalize the resolvent-smoothed noise
increments so that the resulting random variables have second moments
bounded uniformly in $N$ and $\tau$.

For $N\in\nn_+$ and $\tau>0$, define the $V_N$-valued random variable
\begin{align}\label{inc}
G_j^N
&=\tau^{-\widehat\beta/2}
S_{N,\tau}\PP_N\delta_jW, \quad j \in \nn.
\end{align}
The covariance of the projected Gaussian vector need not be diagonal in
the basis $\{e_1,\ldots,e_N\}$. Nevertheless, It\^o isometry, the
spectral representation of $S_{N,\tau}$, and \eqref{noise} give
\begin{align*}
\ee\norm{G_j^N}^2
&=\tau^{1-\widehat\beta}\sum_{k=1}^N
\frac{\norm{Q^{1/2}e_k}_U^2}{(1+\tau\lambda_k)^2}\notag\\
&=\sum_{k=1}^N\lambda_k^{\widehat\beta-1}
\norm{Q^{1/2}e_k}_U^2
\frac{(\tau\lambda_k)^{1-\widehat\beta}}
{(1+\tau\lambda_k)^2}\notag\\
&\le C_{\widehat\beta}
\sum_{k=1}^{\infty}\lambda_k^{\widehat\beta-1}
\norm{Q^{1/2}e_k}_U^2.
\end{align*}
It follows from the facts
$\norm{(-A)^{(\beta-1)/2}}_{\LL_2^0}^2
=\sum_{k=1}^{\infty}\lambda_k^{\beta-1}
\norm{Q^{1/2}e_k}_U^2$ 
and $\lambda_k^{\widehat\beta-\beta}\le
\lambda_1^{\widehat\beta-\beta}$ that 
\begin{align}\label{noise-bound}
\ee\norm{G_j^N}^2 
&\le C_{\widehat\beta}\lambda_1^{\widehat\beta-\beta}
\norm{(-A)^{(\beta-1)/2}}_{\LL_2^0}^2.
\end{align}

For fixed $N\in\nn_+$ and $\tau>0$, the sequence
$\{G_j^N\}_{j\in\nn}$ is independent and identically distributed.
Hence, for every $K>0$ satisfying \eqref{k-cond}, Markov inequality and
\eqref{noise-bound} imply that
\begin{align}\label{prob-g}
\pp(\norm{G_j^N}\le K)
&\ge p_K,
\quad j\in\nn.
\end{align}
The lower bound $p_K$ in \eqref{prob-g} is independent of $N$, $\tau$,
and $j$ and will be used in the rare-event estimates below.

\subsection{The first-step triggering event}

The one-step growth mechanism is initiated once $X_1^N$ exceeds the threshold
$R_{N,\tau,K}$. To estimate the probability of this event, the first numerical
step is decomposed into its deterministic and stochastic parts.

For $N\ge m$ and $\tau>0$, define the deterministic contribution to the first
step by
\begin{align*}
D_{N,\tau}
&=
S_{N,\tau}\PP_NX_0
+\tau S_{N,\tau}\PP_NF(\PP_NX_0).
\end{align*}
In the fixed excited direction $e_m$, define the noise scale and the
normalized scalar increments by
\begin{align}
\label{Zjm}
\sigma_{m,\tau}
&=
\frac{\sqrt{\tau q_m}}{1+\tau\lambda_m},
\qquad
Z_{j,m}
=
\frac{\<\delta_jW,e_m\>}
{\sqrt{\tau q_m}},
\qquad j\in\nn.
\end{align}
By the independence of the Wiener increments and the definition of $q_m$,
the random variables $\{Z_{j,m}\}_{j\in\nn}$ are independent standard normal
random variables.

Since $\PP_Ne_m=e_m$ and
$S_{N,\tau}e_m=(1+\tau\lambda_m)^{-1}e_m$, taking the inner product of the
first-step recursion in \eqref{res} with $e_m$, we obtain
\begin{align}\label{first-comp}
\<X_1^N,e_m\>
&=
\<D_{N,\tau},e_m\>
+\sigma_{m,\tau}Z_{0,m}.
\end{align}

This representation is used below to estimate the probability that the first
iterate enters the growth region.

\begin{lm} \label{lm-trig}
Suppose that Assumptions~\ref{ap-drift} and \ref{ap-noise} hold, and fix
$N\ge m$ and $T,K>0$. For each $M\in\nn_+$ with $M>T$, set $\tau=T/M$.
Then there
exist constants $C_3,C_4>0$ such that
\begin{align}\label{trigger}
\pp(\norm{X_1^N}\ge R_{N,\tau,K})
&\ge C_3M^{\gamma_q}
\exp(-C_4M^{2\gamma_q}).
\end{align} 
\end{lm}

\begin{proof}
By the contraction property of $S_{N,\tau}$ and
$\tau=T/M\le T$, the deterministic
part of the first step satisfies
\begin{align}\label{d-bound}
\norm{D_{N,\tau}}
&\le \norm{\PP_NX_0}+T\norm{\PP_NF(\PP_NX_0)}=:B_N<\infty.
\end{align}
We next estimate the growth threshold $R_{N,\tau,K}$. From \eqref{const} and the identity $\tau=T/M$,  we have
\begin{align*}
a_{N,\tau}^{-1}
&=
\frac{2(M+T\lambda_N)}{c_{\OOO}T}
\le
\frac{2(1+T\lambda_N)}{c_{\OOO}T}M.
\end{align*}
Substituting this estimate into \eqref{threshold}, we obtain
\begin{align}\label{r-bound}
R_{N,\tau,K}
&\le
 C (
1+M^{1/(q-1)}
+M^{(1-\widehat\beta/2)/q})
\le  C M^{1/(q-1)},
\end{align}
where $ C>0$ may depend on the fixed quantities $N$, $T$, and $K$,
but is independent of $M$. The last inequality follows from $M\ge1$ and
$(1-\widehat\beta/2)/q<1/(q-1)$, which holds since $q>1$ and
$\widehat\beta\ge0$. 

To make the first iterate exceed the growth threshold, the Gaussian
contribution must dominate both bounds in \eqref{d-bound} and
\eqref{r-bound}. Since $\tau=T/M$, the noise scale satisfies
\begin{align}\label{sigma-bound}
\sigma_{m,\tau}
&=\frac{\sqrt{Tq_m/M}}{1+T\lambda_m/M}
\ge\frac{\sqrt{Tq_m}}{1+T\lambda_m}M^{-1/2}.
\end{align}
Choose $c_0>0$ such that
$c_0\sqrt{Tq_m}(1+T\lambda_m)^{-1}\ge C+B_N$,
and fix $c_1>c_0$. For $M\in\nn_+$, define
\begin{align*}
\Gamma_M
&=\{c_0M^{\gamma_q}\le Z_{0,m}
\le c_1M^{\gamma_q}\}.
\end{align*}
On $\Gamma_M$, estimate \eqref{sigma-bound} implies that
\begin{align*}
\sigma_{m,\tau}Z_{0,m}
&\ge
\frac{c_0\sqrt{Tq_m}}{1+T\lambda_m}
M^{\gamma_q-1/2}
=
\frac{c_0\sqrt{Tq_m}}{1+T\lambda_m}
M^{1/(q-1)}.
\end{align*}
Combining this estimate with \eqref{first-comp}, \eqref{d-bound}, and \eqref{r-bound} gives the following estimate on $\Gamma_M$:
\begin{align*}
\norm{X_1^N}
&\ge\abs{\<X_1^N,e_m\>}\\
&\ge\sigma_{m,\tau}Z_{0,m}-B_N\\
&\ge( C+B_N)M^{1/(q-1)}-B_N\\
&\ge  C M^{1/(q-1)}
\ge R_{N,\tau,K}.
\end{align*}
The preceding estimate shows that
\begin{align*}
\Gamma_M
&\subset
\{\norm{X_1^N}\ge R_{N,\tau,K}\}.
\end{align*}
It remains to estimate the probability of $\Gamma_M$. Since the standard
normal density is decreasing on $[0,\infty)$, we have
\begin{align*}
\pp(\Gamma_M)
&\ge
\frac{(c_1-c_0)M^{\gamma_q}}{\sqrt{2\pi}}
\exp\Big(-\frac{c_1^2M^{2\gamma_q}}{2}\Big).
\end{align*}
Since
$\Gamma_M\subset\{\norm{X_1^N}\ge R_{N,\tau,K}\}$, this probability estimate
proves \eqref{trigger} with
$C_3=(c_1-c_0)/\sqrt{2\pi}$ and $C_4=c_1^2/2$.
\end{proof}

\subsection{Proof of finite-time divergence result}

The finite-time result is obtained by intersecting the first-step triggering event with the event that all subsequent normalized noise increments remain bounded by $K$. On this intersection, Lemma~\ref{lm-step} can be iterated to produce a pathwise lower bound, which is then combined with the probability of the event to estimate the numerical moment from below.

\begin{proof}[Proof of Theorem~\ref{thm-main}]
Fix $K>0$ satisfying \eqref{k-cond}. For $M\in\nn_+$ with $M>T$, set
$\tau=T/M$ and consider the event
\begin{align*}
\Omega_M
&=
\{\norm{X_1^N}\ge R_{N,\tau,K}\}
\cap
\bigcap_{j=1}^{M-1}
\{\norm{G_j^N}\le K\}.
\end{align*}
Since $X_0$ is deterministic and the Wiener increments over disjoint time
intervals are independent, the random variables
$X_1^N,G_1^N,\ldots,G_{M-1}^N$ are independent. Hence,
Lemma~\ref{lm-trig} and \eqref{prob-g} yield
\begin{align}\label{prob-finite}
\pp(\Omega_M)
&\ge
C_3M^{\gamma_q}
\exp(-C_4M^{2\gamma_q})
p_K^{M-1}.
\end{align}
To derive the pathwise growth on $\Omega_M$, let $j\in\{1,\ldots,M-1\}$ and suppose that
$\norm{X_j^N}\ge R_{N,\tau,K}$. Since
$\norm{G_j^N}\le K$ on $\Omega_M$, applying Lemma~\ref{lm-step} to
\eqref{res} with $v=X_j^N$ and $h=G_j^N$ and using \eqref{inc}, we obtain
\begin{align}\label{rec-grow}
\norm{X_{j+1}^N}
&\ge
\frac{a_{N,\tau}}{2}\norm{X_j^N}^q.
\end{align}
Furthermore, the last term in \eqref{threshold} gives
\begin{align*}
\frac{a_{N,\tau}}{2}R_{N,\tau,K}^{q-1}
&\ge
2^{q-1}>1.
\end{align*}
It follows that
\begin{align*}
\norm{X_{j+1}^N}
\ge
\frac{a_{N,\tau}}{2}
R_{N,\tau,K}^{q-1}\norm{X_j^N}
\ge
\norm{X_j^N}
\ge
R_{N,\tau,K}.
\end{align*}
Starting from $\norm{X_1^N}\ge R_{N,\tau,K}$ on $\Omega_M$, induction shows
that $\norm{X_j^N}\ge R_{N,\tau,K}$ for every $j=1,\ldots,M$. Consequently,
\eqref{rec-grow} holds for every $j=1,\ldots,M-1$ on $\Omega_M$.
 To iterate the lower bound in \eqref{rec-grow}, define
\begin{align*}
U_j
&=
\Big(\frac{a_{N,\tau}}{2}\Big)^{1/(q-1)}
\norm{X_j^N},
\qquad j=1,\ldots,M.
\end{align*}
On $\Omega_M$, the last term in \eqref{threshold} gives $U_1\ge2$, while
\eqref{rec-grow} gives $U_{j+1}\ge U_j^q$. An induction then yields
\begin{align}\label{path}
\norm{X_j^N}
&\ge
\Big(\frac{a_{N,\tau}}{2}\Big)^{-1/(q-1)}
2^{q^{j-1}},
\qquad j=1,\ldots,M.
\end{align} 
Combining \eqref{path} at $j=M$ with \eqref{prob-finite} and using
\eqref{const}, we obtain
\begin{align*}
\ee[\norm{X_M^N}^p]
&\ge
\ee\big[
\boldsymbol{1}_{\Omega_M}\norm{X_M^N}^p
\big]\\
&\ge
C_3M^{\gamma_q}
\exp(-C_4M^{2\gamma_q})
p_K^{M-1}
\Big(\frac{a_{N,\tau}}{2}\Big)^{-p/(q-1)}
2^{pq^{M-1}}\\
&\ge
C_3
\Big(\frac{4}{c_{\OOO}T}\Big)^{p/(q-1)}
M^{\gamma_q+p/(q-1)}
\exp(-C_4M^{2\gamma_q})
p_K^{M-1}
2^{pq^{M-1}}.
\end{align*}
Thus \eqref{moment-bound} holds with
$C_1=C_3(4/(c_{\OOO}T))^{p/(q-1)}$ and $C_2=C_4$.
Since $q>1$, the double-exponential factor $2^{pq^{M-1}}$ dominates all
the remaining polynomial and exponential factors in \eqref{moment-bound}.
Therefore, the right-hand side of \eqref{moment-bound} tends to infinity as
$M\to\infty$, which proves \eqref{finite-div}.
\end{proof}

\section{Long-time divergence with a fixed step size}\label{sec-long}

Throughout this section, the spectral dimension $N\ge m$ and the step size
$\tau\in(0,1)$ are fixed, while the number of time steps tends to infinity.

\begin{proof}[Proof of Theorem~\ref{thm-long}]
Fix $K>0$ satisfying \eqref{k-cond}. Since $N$ and $\tau$ are fixed,
the quantities $R_{N,\tau,K}$ and $\norm{D_{N,\tau}}$ are finite.
Moreover, $\sigma_{m,\tau}>0$. Hence, we may choose
$\ell_1>\ell_0>0$ such that
\begin{align}\label{ell}
\sigma_{m,\tau}\ell_0-\norm{D_{N,\tau}}
&\ge
R_{N,\tau,K}.
\end{align}
Define
\begin{align*}
A_{N,\tau}
&=
\{\ell_0\le Z_{0,m}\le\ell_1\}.
\end{align*}
The standard normality of $Z_{0,m}$ gives
$\pp(A_{N,\tau})>0$. Moreover, on $A_{N,\tau}$,
\eqref{first-comp} and \eqref{ell} yield
\begin{align*}
\norm{X_1^N}
\ge\abs{\<X_1^N,e_m\>}
\ge\sigma_{m,\tau}Z_{0,m}-\norm{D_{N,\tau}}
\ge R_{N,\tau,K}.
\end{align*}
To sustain this growth up to step $j$, define
\begin{align*}
\Omega_j^{N,\tau}
&=
A_{N,\tau}
\cap
\bigcap_{i=1}^{j-1}
\{\norm{G_i^N}\le K\},
\qquad j\in\nn_+.
\end{align*}
By the independence of the Wiener increments and \eqref{prob-g},
\begin{align}\label{prob-long}
\pp(\Omega_j^{N,\tau})
&\ge\pp(A_{N,\tau})p_K^{j-1}.
\end{align}
On $\Omega_j^{N,\tau}$, the induction argument from the proof of
Theorem~\ref{thm-main} leading to \eqref{path} yields
\begin{align}\label{path-long}
\norm{X_i^N}
&\ge
\Big(\frac{a_{N,\tau}}{2}\Big)^{-1/(q-1)}
2^{q^{i-1}},
\qquad i=1,\ldots,j.
\end{align}
Combining \eqref{prob-long} with \eqref{path-long}, we obtain
\begin{align*}
\ee[\norm{X_j^N}^p]
&\ge
\ee [ \boldsymbol{1}_{\Omega_j^{N,\tau}}\norm{X_j^N}^p]
\ge
\pp(A_{N,\tau})p_K^{j-1}
\Big(\frac{a_{N,\tau}}{2}\Big)^{-p/(q-1)}
2^{pq^{j-1}}.
\end{align*}
Since $a_{N,\tau}$, $p_K$, and $\pp(A_{N,\tau})$ are fixed positive
constants and $q>1$, the double-exponential factor $2^{pq^{j-1}}$
dominates the exponential decay $p_K^{j-1}$. Therefore, the right-hand side
tends to infinity as $j\to\infty$, which proves \eqref{long-div}.
\end{proof}

\section{Divergence of Spectral Galerkin Exponential Euler Approximations}
\label{sec-exp}

The preceding divergence results also hold for the spectral Galerkin
exponential Euler approximations 
$\{\widetilde X_j^N\}_{j\in\nn}$, which is defined by
$\widetilde X_0^N=\PP_NX_0$ and
\begin{align}\label{exp-scheme}
\widetilde X_{j+1}^N
&=
\e^{\tau A_N}\widetilde X_j^N
+\tau\e^{\tau A_N}\PP_NF(\widetilde X_j^N)
+\e^{\tau A_N}\PP_N\delta_jW,
\qquad j\in\nn.
\end{align}

For notational convenience, let
\begin{align*}
\widetilde s_{N,\tau}
&=
\e^{-\tau\lambda_N},
\qquad
\widetilde a_{N,\tau}
=
\frac{c_{\OOO}\tau\widetilde s_{N,\tau}}{2},
\end{align*}
and denote by $\widetilde R_{N,\tau,K}$ the expression in
\eqref{threshold} with $a_{N,\tau}$ replaced by
$\widetilde a_{N,\tau}$. The normalized noise increments are defined by
\begin{align}\label{exp-inc}
\widetilde G_j^N
&=
\tau^{-\widehat\beta/2}
\e^{\tau A_N}\PP_N\delta_jW,
\qquad j\in\nn.
\end{align}

With this notation, the divergence properties of \eqref{exp-scheme} are
stated as follows.

\begin{tm} 
Let Assumptions~\ref{ap-drift} and \ref{ap-noise} hold, and fix
$N\ge m$ and $p>0$. Then the following assertions hold.
\begin{enumerate}
\item[(1)]
For every $T>0$, set $\tau=T/M$ for
$M\in\nn_+$ with $M>T$. Then
\begin{align}\label{exp-finite}
\lim_{M\to\infty}
\ee\norm{\widetilde X_M^N}^p
&=\infty.
\end{align}

\item[(2)]
For every fixed $\tau>0$,
\begin{align}\label{exp-long}
\lim_{j\to\infty}
\ee\norm{\widetilde X_j^N}^p
&=\infty.
\end{align}
\end{enumerate}
\end{tm}

\begin{proof}
For $k=1,\ldots,N$, we have
$\e^{\tau A_N}e_k=\e^{-\tau\lambda_k}e_k$. Therefore,
\begin{align}\label{exp-res}
\widetilde s_{N,\tau}\norm v
&\le
\norm{\e^{\tau A_N}v}
\le
\norm v,
\qquad v\in V_N.
\end{align}
By It\^o isometry and \eqref{exp-inc}, we obtain
\begin{align*}
\ee\norm{\widetilde G_j^N}^2
&=
\sum_{k=1}^N
\lambda_k^{\widehat\beta-1}
\norm{Q^{1/2}e_k}_U^2
(\tau\lambda_k)^{1-\widehat\beta}
\e^{-2\tau\lambda_k}\\
&\le
\widetilde C_{\widehat\beta}
\sum_{k=1}^N
\lambda_k^{\widehat\beta-1}
\norm{Q^{1/2}e_k}_U^2,
\end{align*}
where
$\widetilde C_{\widehat\beta}
=\sup_{x>0}x^{1-\widehat\beta}\e^{-2x}<\infty$.
Using Assumption~\ref{ap-noise} and
$\lambda_k^{\widehat\beta-\beta}
\le\lambda_1^{\widehat\beta-\beta}$, we further get
\begin{align}\label{exp-noise}
\ee\norm{\widetilde G_j^N}^2
&\le
\widetilde C_{\widehat\beta}
\lambda_1^{\widehat\beta-\beta}
\norm{(-A)^{(\beta-1)/2}}_{\LL_2^0}^2.
\end{align}
Choose $K>0$ such that the right-hand side of \eqref{exp-noise} is
strictly smaller than $K^2$, and define
\begin{align*}
\widetilde p_K
&=
1-
\frac{\widetilde C_{\widehat\beta}
\lambda_1^{\widehat\beta-\beta}}{K^2}
\norm{(-A)^{(\beta-1)/2}}_{\LL_2^0}^2
\in(0,1).
\end{align*}
Since $\{\widetilde G_j^N\}_{j\in\nn}$ is independent and identically
distributed, Markov inequality and \eqref{exp-noise} yield
\begin{align}\label{exp-prob}
\pp(\norm{\widetilde G_j^N}\le K)
&\ge
\widetilde p_K,
\qquad j\in\nn.
\end{align}
For $\widetilde X_j^N$ and $\widetilde G_j^N$ satisfying
$\norm{\widetilde X_j^N}\ge \widetilde R_{N,\tau,K}$ and
$\norm{\widetilde G_j^N}\le K$, the same argument as in the
proof of Lemma~\ref{lm-step}, with $S_{N,\tau}$ replaced by
$\e^{\tau A_N}$ and using \eqref{exp-res}, yields
\begin{align}\label{exp-grow}
\norm{\widetilde X_{j+1}^N}
&\ge
\frac{\widetilde a_{N,\tau}}{2}
\norm{\widetilde X_j^N}^q.
\end{align}
To show that the growth mechanism in \eqref{exp-grow} can be
initiated, we examine the first iterate.
Taking the inner product of the first step of \eqref{exp-scheme} with
$e_m$, we obtain
\begin{equation}\label{exp-first}
\<\widetilde X_1^N,e_m\>
=
\<\widetilde D_{N,\tau},e_m\>
+\widetilde\sigma_{m,\tau}Z_{0,m},
\end{equation}
where
$\widetilde D_{N,\tau}
=
\e^{\tau A_N}\PP_NX_0
+\tau\e^{\tau A_N}\PP_NF(\PP_NX_0)$
,
$\widetilde\sigma_{m,\tau}
=
\e^{-\tau\lambda_m}\sqrt{\tau q_m}$,
 and $Z_{0,m}\sim\mathcal N(0,1)$ is defined in
\eqref{Zjm}.

For assertion~(1), let $\tau=T/M$. The contraction property of
$\e^{\tau A_N}$ and the definitions above imply that there exist constants
$\widetilde B_N,\widetilde C_1,\widetilde C_2>0$, independent of $M$, such that
\begin{align*}
\norm{\widetilde D_{N,\tau}}
&\le \widetilde B_N,
\qquad
\widetilde R_{N,\tau,K}
\le \widetilde C_1M^{1/(q-1)},
\qquad
\widetilde\sigma_{m,\tau}
\ge \widetilde C_2M^{-1/2}.
\end{align*}
Together with \eqref{exp-first}, these estimates allow the first-step
construction in the proof of Lemma~\ref{lm-trig} to be applied. The
pathwise argument in the proof of Theorem~\ref{thm-main}, using
\eqref{exp-prob} and \eqref{exp-grow}, then proves \eqref{exp-finite}.

For assertion~(2), fix $\tau>0$. Then
$\widetilde R_{N,\tau,K}$ and $\norm{\widetilde D_{N,\tau}}$ are finite,
whereas $\widetilde\sigma_{m,\tau}>0$. In view of \eqref{exp-first}, the
first-step construction and the pathwise argument in the proof of
Theorem~\ref{thm-long}, together with \eqref{exp-prob} and
\eqref{exp-grow}, prove \eqref{exp-long}.
\end{proof}

\section{Numerical experiments}\label{sec-num}

This section presents two numerical experiments corresponding to the
finite-time and long-time divergence results. The finite-time experiment
considers $\tau=T/M\to0$ as $M\to\infty$ with $N$ and $T$ fixed, whereas
the long-time experiment considers $j\to\infty$ with $N$ and $\tau$ fixed.
They illustrate Theorems~\ref{thm-main} and \ref{thm-long}, respectively.
In each experiment, we examine both the pathwise amplification following the
first-step trigger and the contribution of the triggering event to the second
moment.

The triggering events lie far in the Gaussian tail and are unlikely to be
observed by standard Monte Carlo sampling with a feasible sample size. We
therefore generate paths conditionally on these events and multiply the
resulting conditional empirical second moments by the probability factors
used in the corresponding proofs. The computed quantities are thus
rare-event contributions to the second moment, rather than Monte Carlo
approximations of the full second moment.

\subsection{Test equation and fully discrete approximation}

We take $\OOO=(0,1)$ with homogeneous Dirichlet boundary conditions. The
eigenfunctions and eigenvalues of $-A$ are
$e_k(x)=\sqrt{2}\sin(k\pi x)$ and $\lambda_k=k^2\pi^2$, respectively, for
$k\in\nn_+$. We consider the stochastic Allen--Cahn equation, corresponding to
$f(\xi)=\xi-\xi^3$, $\xi \in \mathbb R$, and $X_0=0$, so Assumption~\ref{ap-drift} holds with
$q=3$. To isolate the role of a single excited direction, we choose the
rank-one noise coefficient
\begin{align*}
Q =e_1\otimes e_1:U\to H.
\end{align*}
Thus $Q e_1=e_1$ and $Q e_k=0$ for $k\ge2$. Moreover,
$q_1=\norm{Q^{1/2} e_1}^2=1$ and
$\norm{(-A)^{(\beta-1)/2}}_{\LL_2^0}^2
=\lambda_1^{\beta-1}<\infty$ for every $\beta\ge0$. Hence,
Assumption~\ref{ap-noise} holds with $m=1$ for every $\beta\ge0$. In the
experiment we take $\beta=1$, and thus $\widehat\beta=1$. For the threshold
in \eqref{threshold}, we take $L_2=L_3=c_{\OOO}=1/2$.

Writing $X_j^N=\sum_{k=1}^Ny_{j,k}e_k$, the fully discrete scheme takes the
form
\begin{align}\label{num-scheme}
y_{j+1,k}
&=
\frac{1}{1+\tau\lambda_k}
\Big[
y_{j,k}
+\tau\<F(X_j^N),e_k\>
+\sqrt{\tau}\,\xi_{j,k}
\Big],
\qquad k=1,\ldots,N,
\end{align}
where $\xi_j=(\xi_{j,1},\ldots,\xi_{j,N})$ is centered Gaussian with
covariance matrix $Q_N=\operatorname{diag}(1,0,\ldots,0)$.
Thus $\xi_{j,1}$ is standard normal and $\xi_{j,k}=0$ for $k\ge2$. The
nonlinear Fourier coefficients in \eqref{num-scheme} are computed using
midpoint quadrature. Throughout the experiments, we take $N=4$, $K=1.1$,
and $S=1000$, where $K$ bounds the normalized noise increments and $S$ is the
number of conditioned paths.

Because the conditioned paths grow double exponentially, all path norms and
moment contributions are computed on the logarithmic scale to avoid numerical
overflow. This logarithmic rescaling is algebraically equivalent to
\eqref{num-scheme} and does not modify the numerical method. The theoretical
pathwise lower envelope is defined by
\begin{align}\label{log-rec}
\begin{split}
L_1
&=
\log2-\frac{1}{q-1}\log(a_{N,\tau}/2), \\
L_{j+1}
&=
qL_j+\log(a_{N,\tau}/2),
\qquad j\ge1.
\end{split}
\end{align}
By \eqref{path}, $\log\norm{X_j^N}\ge L_j$ on the rare event considered in
the proof.

\subsection{Conditional sampling and the finite-time experiment}

We first consider the finite-time regime of Theorem~\ref{thm-main}. For a
fixed terminal time $T>0$, let $\tau=T/M$. Since $X_0=0$, the first iterate
satisfies $X_1^N=\sigma_{1,\tau}Z_{0,1}e_1$. Since $q=3$, we have
$\gamma_q=1$. Choose $c_0>0$ such that
$\sigma_{1,\tau}c_0M\ge R_{N,\tau,K}$ for every tested value of $M$, and
define
\begin{align*}
A_M
&=
\{c_0M\le Z_{0,1}\le1.1c_0M\}.
\end{align*}
This is the triggering event used in Lemma~\ref{lm-trig}. By construction,
$A_M\subset\{\norm{X_1^N}\ge R_{N,\tau,K}\}$. Moreover, the Gaussian-density
estimate used in the proof of Lemma~\ref{lm-trig} gives
\begin{align*}
\pp(A_M)
&\ge
\frac{0.1c_0M}{\sqrt{2\pi}}
\exp\Big(-\frac{(1.1c_0)^2M^2}{2}\Big)
=:p_M.
\end{align*}

We sample the first Gaussian increment conditionally on $A_M$ and every
subsequent increment conditionally on $\{\norm{G_j^N}\le K\}$. Since only
the first noise mode is active, the probability of each subsequent
moderate-increment event is
$r_{M,K}=\pp(\norm{G_j^N}\le K)
=2\Phi(K(1+\tau\lambda_1))-1$, where $\Phi$ denotes the standard normal
distribution function. 
Let
$\Omega_M=A_M\cap\bigcap_{j=1}^{M-1}\{\norm{G_j^N}\le K\}$.
By independence,
$\pp(\Omega_M)\ge p_Mr_{M,K}^{M-1}$. Recall that
\begin{align*}
\ee \norm{X_M^N}^2
&\ge
\ee[
\boldsymbol{1}_{\Omega_M}\norm{X_M^N}^2
].
\end{align*}
Using the preceding probability bound and $S$ independent samples
conditioned on $\Omega_M$, we approximate a lower bound for this rare-event
contribution by
\begin{align*}
\widehat{\mathcal C}_M
&=
p_Mr_{M,K}^{M-1}
\frac1S\sum_{s=1}^S\norm{X_M^{N,(s)}}^2.
\end{align*}

\begin{figure}[htbp]
\centering
\includegraphics[width=0.96\textwidth]
{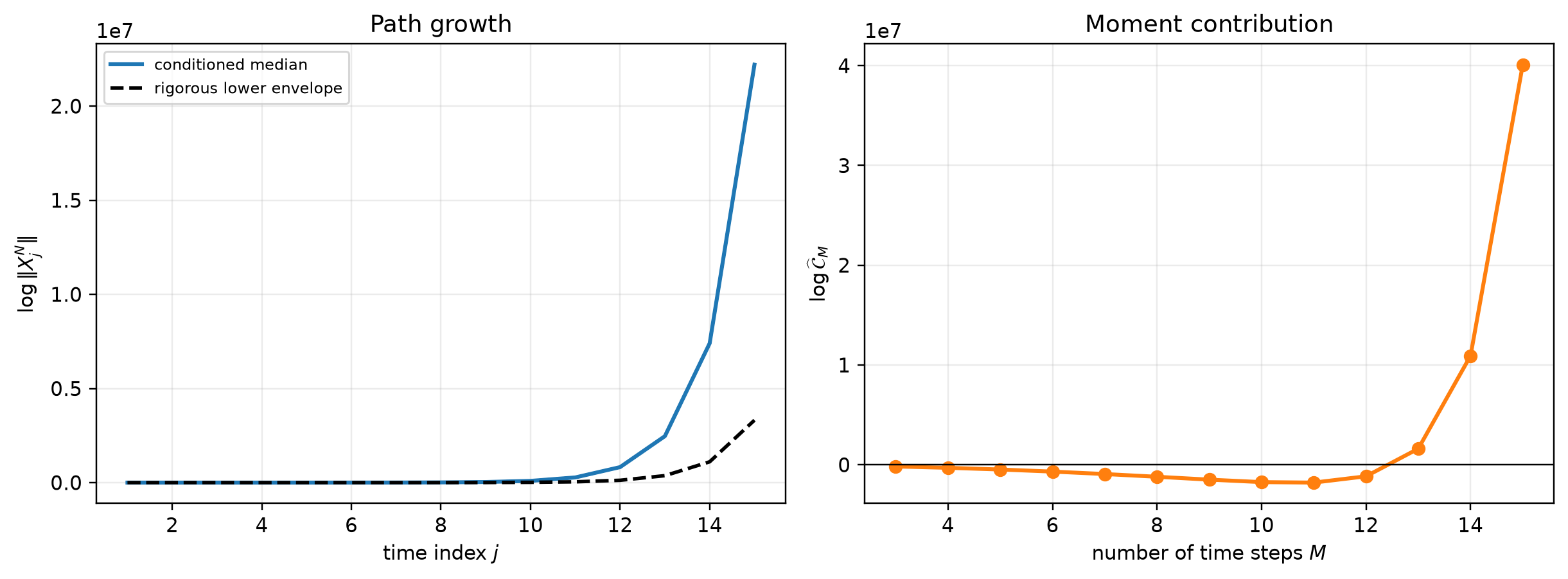}
\caption{Finite-time path growth and second-moment contribution.}
\label{fig-finite}
\end{figure}

We take $T=1$ and $M=3,\ldots,15$. The left panel of
Figure~\ref{fig-finite} shows the conditioned trajectories for $M=15$
together with the lower envelope in \eqref{log-rec}. The conditioned path
norms remain above this envelope and exhibit the predicted repeated
amplification. The right panel shows $\log\widehat{\mathcal C}_M$. Its rapid
growth from $M=13$ onward indicates that the pathwise amplification has begun
to dominate the probability cost of the rare event.

\subsection{Conditional long-time experiment with a fixed step size}

We next consider the long-time regime of Theorem~\ref{thm-long}, where $N$
and $\tau$ are fixed. Let $\ell_0=R_{N,\tau,K}/\sigma_{1,\tau}$,
$\ell_1=1.1\ell_0$, and
$A_{N,\tau}=\{\ell_0\le Z_{0,1}\le\ell_1\}$. Then
$\pp(A_{N,\tau})=\Phi(\ell_1)-\Phi(\ell_0)>0$, and the first iterate enters
the growth region on $A_{N,\tau}$.

We sample the first Gaussian increment conditionally on $A_{N,\tau}$ and
every subsequent increment conditionally on $\{\norm{G_j^N}\le K\}$. Denote
the probability of each subsequent event by
$r_{\tau,K}=\pp(\norm{G_j^N}\le K)
=2\Phi(K(1+\tau\lambda_1))-1$, and define
$\Omega_J^{N,\tau}=A_{N,\tau}\cap
\bigcap_{j=1}^{J-1}\{\norm{G_j^N}\le K\}$. By independence,
$\pp(\Omega_J^{N,\tau})=\pp(A_{N,\tau})r_{\tau,K}^{J-1}$. Recall that
\begin{align*}
\ee \norm{X_J^N}^2
&\ge
\ee[
\boldsymbol{1}_{\Omega_J^{N,\tau}}\norm{X_J^N}^2
].
\end{align*}
Using $S$ independent samples conditioned on $\Omega_J^{N,\tau}$, we compute
\begin{align*}
\widehat{\mathcal C}_J^{\mathrm{long}}
&=\pp(A_{N,\tau})r_{\tau,K}^{J-1}
\frac1S\sum_{s=1}^S\norm{X_J^{N,(s)}}^2,
\end{align*}
which approximates the rare-event contribution to the second moment.

\begin{figure}[htbp]
\centering
\includegraphics[width=0.96\textwidth]
{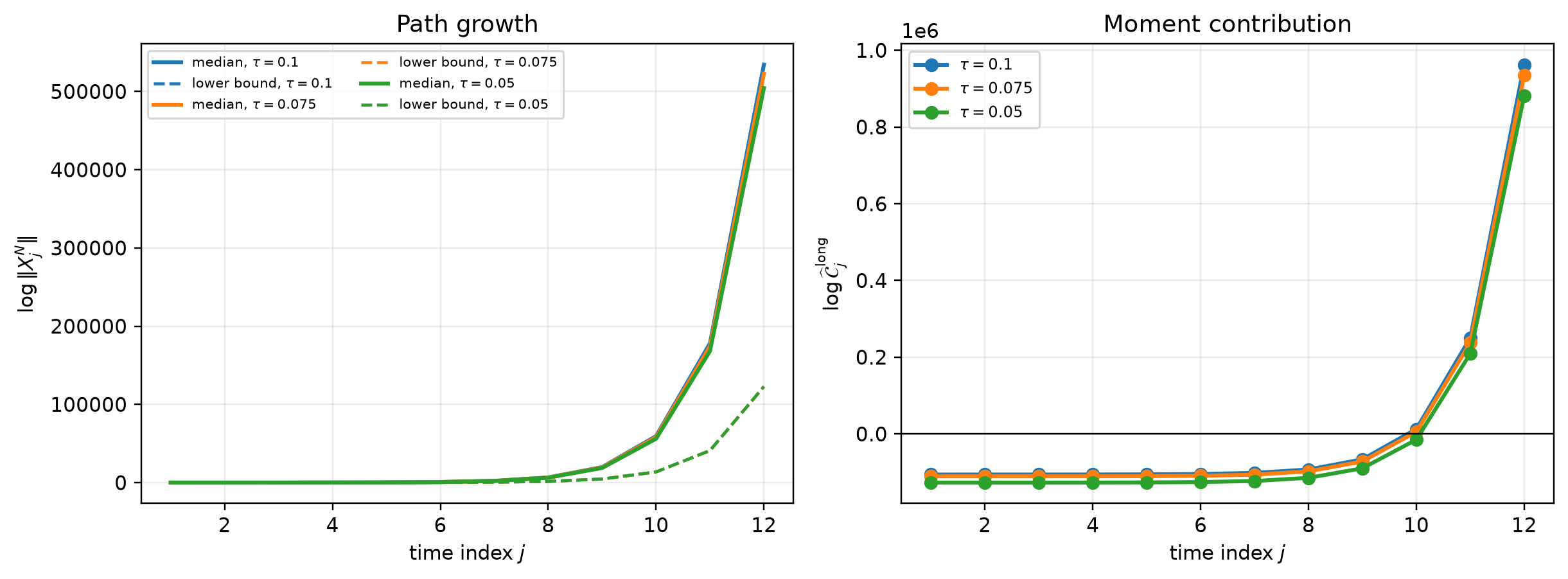}
\caption{Long-time path growth and second-moment contributions for fixed
step sizes.}
\label{fig-long}
\end{figure}

We use $\tau\in\{0.1,0.075,0.05\}$ and $J=1,\ldots,12$. The left panel of
Figure~\ref{fig-long} shows that the conditioned path norms exhibit the
predicted repeated cubic amplification for all three step sizes. In the right
panel, $\log\widehat{\mathcal C}_J^{\mathrm{long}}$ grows rapidly from
$J=10$ or $J=11$ onward, indicating that the pathwise amplification has begun
to dominate the probability cost of the moderate increments.

\section*{Funding Declaration}

The authors are supported by the National Natural Science Foundation of China, No. 12671474, Guangdong Basic and Applied Basic Research Foundation, No. 2024A1515012348, and Shenzhen Basic Research Special Project (Natural Science Foundation) Basic Research (General Project), No. JCYJ20240813094919026.

\bibliographystyle{amsplain}
\bibliography{bib}

\end{document}